\documentclass[12pt]{amsart}
\usepackage{amsmath, amssymb}
\newtheorem{theorem}{\sc Theorem}[section]
\newtheorem{lemma}[theorem]{\sc Lemma}
\newtheorem{proposition}[theorem]{\sc Proposition}
\newtheorem{corollary}[theorem]{\sc Corollary}

\newcommand{\f }{\phi }

\newcommand{\bt}{\begin{theorem}}
\newcommand{\et}{\end{theorem}}
\newcommand{\bc}{\begin{corollary}}
\newcommand{\ec}{\end{corollary}}
\newcommand{\bpr}{\begin{proposition}}
\newcommand{\epr}{\end{proposition}}
\newcommand{\be}{\begin{equation}}
\newcommand{\ee}{\end{equation}}
\newcommand{\bp}{\begin{proof}}
\newcommand{\ep}{\end{proof}}
\newcommand{\bconj}{\begin{conj}}
\newcommand{\econj}{\end{conj}}
\newcommand{\bl}{\begin{lemma}}
\newcommand{\el}{\end{lemma}}
\newcommand{\bh}{\begin{hyp}}
\newcommand{\eh}{\end{hyp}}
\newcommand{\br}{\begin{remark}}
\newcommand{\er}{\end{remark}}

\newcommand{\g}{\gamma}
\newcommand{\F}{{\Bbb F}}

\usepackage{abstract} 

\title[Coprime automorphisms]{Profinite groups admitting automorphisms whose fixed points are Engel}
\author[V. Machado]{V\'itor Machado} 
\address{V\'itor Machado: Department of Mathematics, University of Brasilia, Brasilia, DF, Brazil}
\email{vitormm44@gmail.com}

\author[P. Shumyatsky]{Pavel Shumyatsky} 
\address{Pavel Shumyatsky: Department of Mathematics, University of Brasilia, Brasilia, DF, Brazil}
\email{pavel2040@gmail.com}



\begin{document}

\maketitle

\begin{abstract}
Let $G$ be a profinite group admitting a (continuous) coprime automorphism  $\phi$  of finite order such that every element of $C_G(\phi)$ is a right Engel element of $G$ and for every $\psi\in\left<\phi\right>$ every element of $C_G(\psi)$ is left Engel.  We show that $G$ is locally nilpotent. The case where $\phi$ is of prime order was earlier established by Acciarri, Khukhro and Shumyatsky. If $\phi=1$, this is a well-known theorem of Wilson and Zelmanov.
\end{abstract}

\section{Introduction}

Let $G$ be a profinite group and let $\phi$ be a (continuous) automorphism of $G$ of
finite order. We say for short that $\phi$ is a coprime automorphism of G if its order is
coprime to the orders of elements of $G$ (understood as Steinitz numbers), in other
words, if $G$ is an inverse limit of finite groups of order coprime to the order of
$\phi$. Coprime automorphisms of profinite groups have many properties similar to
the properties of coprime automorphisms of finite groups. 

For example, if $\phi$ is a coprime automorphism of prime order $q$ such that $C_G(\phi) = 1$,
Thompson’s theorem \cite{tho} implies that $G$ is pronilpotent and Higman’s theorem \cite{hi}
implies that $G$ is nilpotent of class bounded in terms of $q$ only.

In this paper we consider profinite groups admitting coprime automorphisms whose fixed points are Engel elements. Recall that the
$n$-Engel word $[y,_nx]$ is defined recursively by $[y,_0x] = y$ and $[y,_{i+1}x] = [[y,_ix], x]$.
An element $g$ of a group $G$ is said to be left Engel if for any $x\in G$ there is
an integer $n = n(g, x)$ such that $[x,_ng] = 1$ and right Engel if for any $x\in G$ there is
an integer $n = n(g, x)$ such that $[g,_nx] = 1$.
If all elements of a group are right
Engel (therefore also left Engel), then the group is called an Engel group. By a
theorem of Wilson and Zelmanov \cite{wize} based on Zelmanov’s results \cite{ze1,ze2,ze3} on Engel
Lie algebras, an Engel profinite group is locally nilpotent. Recall that a group is said to be locally nilpotent if every finite subset generates a nilpotent subgroup.
The following theorem was proved in \cite{shumy2018}. 

\begin{theorem}\label{acci} Suppose that $\phi$ is a coprime automorphism of prime order of a
profinite group $G$. If every element of $C_G(\phi)$ is a right Engel element of $G$, then
$G$ is locally nilpotent.
\end{theorem}

It is well-known that there exist nonnilpotent finite groups admitting fixed-point-free coprime automorphisms of composite order (see, for example, \cite[Theorem 10.1.6]{go}). Therefore, unless some additional hypothesis is introduced, the assumption that in Theorem \ref{acci} the automorphism has prime order is necessary. 

In this paper we extend Theorem \ref{acci} as follows.

\begin{theorem}\label{main1} Suppose that $\phi$ is a coprime automorphism of a profinite group $G$ such that for every nontrivial $\psi\in\left<\phi\right>$ every element of $C_G(\psi)$ is a left Engel element of $G$. If every element of $C_G(\phi)$ is a right Engel element of $G$, then $G$ is locally nilpotent.
\end{theorem}

The proof of Theorem \ref{main1} begins with the observation that a group $G$ satisfying
the hypothesis is pronilpotent. Assuming in addition that $G$ is finitely generated, it remains to prove
that all Sylow p-subgroups $S_p$ of $G$ are nilpotent with a uniform upper bound for the
nilpotency class. This is achieved in two stages. First a bound for the nilpotency
class of $S_p$ depending on $p$ is obtained for all $p$. Then a bound independent of $p$
is obtained for all sufficiently large primes $p$. At both stages we apply Lie ring
methods, and the crucial tool is Zelmanov’s theorem \cite{ze1,ze2,ze3} on Lie algebras and
some of its consequences. Other important ingredients include criteria for a pro-$p$
group to be $p$-adic analytic in terms of the associated Lie algebra due to Lazard \cite{laz}
and in terms of bounds for the rank due to Lubotzky and Mann \cite{lubotzky-mann} and a theorem
of Bahturin and Zaicev \cite{bahturin-zaicev} on Lie algebras admitting a group of automorphisms
whose fixed-point subalgebra is $PI$.

\section{Preliminaries}

We always consider a profinite group as a topological group. A~subgroup of a topological group will always mean a closed subgroup, all homomorphisms are continuous, and quotients are by closed normal subgroups. This also applies to taking commutator subgroups, normal closures, subgroups generated by subsets, etc. We say that a subgroup is generated by a subset $X$ if it is generated by $X$ as a topological group. Note that if $\f$ is a continuous automorphism of a topological group $G$, then the fixed-point subgroup $C_G(\f )$  is closed. 

Recall that a {pronilpotent} group is a pro-(finite nilpotent) group, that is, an inverse limit of finite nilpotent groups. For a prime $p$, a pro-$p $ group is  an inverse limit of finite $p $-groups.  The Frattini subgroup of a pro-$p$ group $\Phi(P)=P^pP'$ is the subgroup generated by all $p$-th powers of elements from $P$ and the commutator subgroup. A subset  generates  $P$ (as a topological group) if and only if its image  generates the elementary abelian quotient $P/(P'P^p )$. See, for example, \cite{wil} for these and other properties of profinite groups.

The following lemma lists some well-known properties of coprime automorphisms of profinite groups. It is well-known in the case where $G$ is finite (see for example \cite[Ch.~5 and 6]{go}). The profinite variation is straightforward using the inverse limit argument. In the sequel the lemma will often be used without explicit references.

\begin{lemma}\label{cc}
Let  $A$ be a group of coprime automorphisms of a profinite group $G$. Then
\begin{enumerate}
\item[(i)] $G=[G,A]C_{G}(A)$. If $G$ is abelian, then $G=[G,A] \times C_{G}(A)$.
\item[(ii)] $[G,A,A]=[G,A]$. 
\item[(iii)] $C_{G/N}(A)=NC_G(A)/N$ for every $A$-invariant normal subgroup $N$ of $G$.
\item[(iv)] If $[G/\Phi(G),A]=1$, then $[G,A]=1$.
\item[(v)] $G$ contains an $A$-invariant Sylow $p$-subgroup for every prime divisor $p$ of $|G|$.
\end{enumerate}
\end{lemma}

We will need the following well-known theorem due to Hall in \cite{hall}.

\begin{theorem}
\label{T:hall}
 A group $G$ is nilpotent whenever it has a normal subgroup N such that $G/[N,N]$ and $N$ are nilpotent.
\end{theorem}

The next result is straightforward from the Burnside Basis Theorem (see for example \cite[Proposition 1.9]{dixon}).

\begin{lemma}
\label{T:burnside}
Let $d$ be a positive integer and $G$ a pro-$p$ group that can be generated by $d$ elements. If $G=\left< X\right>$, then $X$ contains elements $x_1,\dots,x_d$ such that  $G=\left< x_1,\dots,x_d\right>$.
\end{lemma}

We will require the following classical theorem of Baer \cite{baer}.
\begin{theorem}
\label{baer}
 Let $G$ be a finite group. 
 \begin{enumerate}
 \item The left Engel elements of $G$ are contained in the Fitting subgroup $F(G)$;
  \item The right Engel elements of $G$ are contained in the hypercentre $Z_\infty(G)$.
 \end{enumerate}
\end{theorem}

Throughout, by a linear group we mean a group of linear transformations of a finite-dimensional vector space. The next theorem was established by Gruenberg \cite{gruen}. Recall that the Hirsch-Plotkin radical $HP(G)$ of a group $G$ is the unique maximal locally nilpotent normal subgroup of $G$. If $G$ is a profinite group, $HP(G)$ is not necessarily a closed subgroup.

\begin{theorem}
\label{gruen}
 Let $G$ be a linear group. 
 \begin{enumerate}
 \item The left Engel elements of $G$ are contained in $HP(G)$;
  \item The right Engel elements of $G$ are contained in the hypercentre $Z_\infty(G)$.
 \end{enumerate}
\end{theorem}

\begin{lemma}\label{left}
Let $G=M\left < a \right >$ be a profinite group, where $M$ is an abelian normal subgroup and $a$ a left Engel element. Then $G$ is nilpotent.
\end{lemma}

\begin{proof} For every $i \geq 1$ set $S_i = \{ m \in M \ | \ [m,_i a] =1  \}$. Note that the sets $S_i$ are closed and $M=\displaystyle \bigcup_i S_i$. Hence, by the Baire category theorem (\cite{kelley}, Theorem 34), one of these sets $S_i$ contains an open subset of $M$, which means there is an element $b\in M$, an open normal subgroup $N\unlhd G$ and a number $j$ such that $[x,_j a]=1$ for all $x \in b(N\cap M)$. Since $M$ is abelian, we have $[N,_ja]=1$. Now consider the action of $a$ on $M/(M \cap N)$. As $M/(M \cap N)$ is finite, there exists $k$ such that $[M/(M \cap N),_ka]=1$. Then $[M,_{k+j}a]=1$ and the lemma follows.
\end{proof}

\begin{lemma}\label{P:engel}
Let $G=MA$ be a profinite group, where $M$ is an abelian normal subgroup and $A$ is an abelian group generated by finitely many left Engel element. Then $G$ is nilpotent.
\end{lemma}

\begin{proof}
    Write $A = \left < a_1, \ldots, a_l \right >$, where $a_i$ are left Engel. As $G/M$ is abelian, any subgroup containing $M$ is normal in $G$. Then each subgroup $M\left < a_i \right >$ is normal in $G$ and nilpotent by Lemma \ref{left}. So $G$ is a product of finitely many nilpotent normal subgroups. Hence the result.
\end{proof}

The following lemma is taken from \cite{shumy2018}.

\begin{lemma}
\label{lemma33}
    Suppose that $G$ is a finitely generated pro-$p$ group, $M$ is an abelian normal subgroup equal to the normal closure $M = \left < T^G \right >$ of a finite set $T$ consisting of right Engel elements of $G$. If $G/M$ is nilpotent, then $G$ is nilpotent.
\end{lemma}

We will now show that, under the hypothesis of Theorem \ref{main1}, the group $G$ is pronilpotent. In view of the inverse limit argument, it is sufficient to establish this fact for finite groups.

\begin{lemma}
    Let $G$ be a finite group satisfying the hypothesis of Theorem \ref{main1}. Then $G$ is nilpotent.
\end{lemma}

\begin{proof}
Let $G$ be a counterexample of minimal order. By Theorem \ref{baer}, left Engel elements belong to the Fitting subgroup. Choose $\psi \in \left < \phi \right >$ such that $\psi$ has prime order. Observe that $\psi$ is fixed-point-free on $G/F(G)$, which implies that $G/F(G)$ is nilpotent by \cite{tho}. Thus, $G$ is nilpotent-by-nilpotent and so, in particular, $G$ is soluble. 
    
Let $M$ be a minimal $\phi$-invariant normal subgroup of $G$. Clearly, $M$ is an elementary abelian $p$-group. By the minimality of $G$, we have that $G/M$ is nilpotent.  Since $G$ is not nilpotent, there is a prime $q\neq p$ and a $\phi$-invariant Sylow $q$-subgroup $Q\leq G$ that does not commute with $M$. By the minimality of $G$, we have $G=MQ$. Observe that $N = C_Q(M)$ is a $\phi$-invariant normal $q$-group. If $N \neq 1$, then $G/N$ is nilpotent by the minimality of $G$. In this case $Q \unlhd G$ and $[M,Q]=1$, a contradiction. Hence, $N=1$ and $M = F(G)$. We know that $C_G(\psi) \subseteq M$ for all nontrivial $\psi \in \left < \phi \right >$. This means that $Q\left < \phi \right >$ is a Frobenius group acting on $M$. It follows from \cite[Theorem 3.4.4]{go} that $C_M(\phi) \neq 1$. By Theorem \ref{baer} (2) we have $C_M(\phi) \leq Z_\infty(G)$. Because of minimality of $M$, we conclude that $M\leq Z_\infty(G)$ and so $G$ is nilpotent.
 \end{proof}

\section{Lie algebras associated to groups}

Products in Lie rings and algebras are called commutators. We use simple commutator notation for left-normed commutators  $[x_1,\dots  , x_k] = [\dots[x_1, x_2],\dots ,  x_k]$, and the short-hand for Engel commutators $[x,{}_ny]=[x,y,y,\dots, y]$ with $y$ occurring $n$ times.
An element $a$ of a Lie ring or a Lie algebra $L$ is said to be {ad-nilpotent} if there exists a positive integer
$n$ such that $[x,{}_n a] = 0$ for all $x\in L$.
If $n$ is the least integer with this property, then we say that $a$ is ad-nilpotent of index $n$.

The next theorem is a deep result of Zelmanov \cite{ze1,ze2,ze3}.

\bt\label{t-z}
 Let $L$ be a Lie algebra over a field and suppose that $L$ satisfies
a polynomial identity. If $L$ can be generated by a finite set $X$ such that every
commutator in elements of $X$ is ad-nilpotent, then $L$ is nilpotent.
\et

An important criterion for a Lie algebra to satisfy a polynomial identity
is provided by the next theorem, which was proved by Bahturin and Zaicev for
soluble group of automorphisms \cite{bahturin-zaicev} (and later extended by Linchenko to the general case \cite{lin}). We use the centralizer notation for the fixed point subring $C_L(A)$ of a group of automorphisms $A$ of $L$.

\bt\label{t-bz}
Let $L$ be a Lie algebra over a field $K$. Assume that a finite
group $A$ acts on $L$ by automorphisms in such a manner that $C_L(A)$ satisfies
a polynomial identity. Assume further that the characteristic of $K$ is either $0$
or coprime with the order of $A$. Then $L$ satisfies a polynomial identity.
\et

Both Theorems~\ref{t-z} and \ref{t-bz} admit respective quantitative versions (see for
example \cite{khushu99}). For our purposes, we shall need the following proposition for Lie rings proved in \cite{danilo}, which combines both versions. As usual, $\gamma _i(L)$ denotes the $i$-th term of the lower central series of $L$.

\bpr\label{p-danilo}
Let $L$ be a Lie ring and $A$ a finite group of automorphisms of
$L$ such that $C_L(A)$ satisfies a polynomial identity $f\equiv 0$. Suppose that
$L$ is generated by an $A$-invariant set of $m$ elements such that every commutator in these elements is ad-nilpotent of index at most $n$. Then there exist positive
integers $e$ and $c$ depending only on $|A|$, $f$,  $m$, and $n$ such that $e\gamma _c(L) = 0$.
\epr

The next result is immediate from \cite[Proposition 2.3]{shumy2000}.
\bl\label{2000} Let $L$ be a finitely generated Lie ring admitting an automorphism $\phi$ of finite order such that  $|\phi|L=L$ and $C_L(\phi)=0$. Suppose that for every nontrivial $\psi\in\left<\phi\right>$ the centralizer $C_L(\psi)$ is spanned by a set of elements in which every commutator is ad-nilpotent in $L$. Then $L$ is nilpotent.
\el

We now remind the reader of one of the ways of associating a
Lie ring with a group. A series of subgroups of a group $G$
\be\label{e-ser}
G = G_1\geq G_2\geq \cdots
\ee
is called a \textit{filtration} (or an \textit{$N$-series}, or a \textit{strongly central series}) if
\be\label{e-fil}
[G_i,G_j] \leq G_{i+j}\qquad \text{for all}\quad i, j.
 \ee
 For any filtration \eqref{e-ser} we can define an associated Lie ring $L(G)$ with additive group
$$
L(G)=\bigoplus _{i}G_i/G_{i+1},
$$
where the  factors $L_i = G_i/G_{i+1}$ are additively written. The Lie product is defined on
homogeneous elements $xG_{i+1}\in L_i$, $yG_{j+1}\in L_j$ via the group commutators by
$$
[xG_{i+1},\, yG_{j+1}] = [x, y]G_{i+j+1}\in L_{i+j}
$$
and extended to arbitrary elements of $L(G)$ by linearity. Condition~\eqref{e-fil} ensures that this Lie product is well-defined, and group commutator identities imply that $L(G)$ with these operations is a Lie ring. If all factors $G_i/G_{i+1}$ of a filtration \eqref{e-ser} have prime exponent~$p $,
then $L(G)$ can be viewed as a Lie algebra over the field of $p $ elements $\F_p $. If all terms of \eqref{e-ser} are invariant under an automorphism $\f$ of the group $ G$, then $\f$  naturally induces an automorphism of $L(G)$.

We shall normally indicate which filtration is used for constructing an associated Lie ring. One example of a filtration \eqref{e-ser} is given by the lower central series, the terms of which are denoted by $\g _1(G)=G$ and $\g _{i+1}(G)=[\g _i(G),G]$.  It is worth noting that the corresponding associated Lie ring $L(G)$ is generated by the homogeneous component $L_1=G/\g _2(G)$ \cite[Corollary 3.2.4]{khukhro}. We have the following theorem (see for example \cite[Lemma 3.2.3 (b)]{khukhro}).
\begin{theorem}\label{c} If the group $G$ is pronilpotent and $L(G)$ is nilpotent of class $c$, then also $G$ is nilpotent of the same class $c$.
\end{theorem}

 Another example, for a fixed prime number $p $, is the \textit{Zassenhaus $p $-filtration} (also called the \textit{$p $-dimension series}), which is defined by
$$
G_i=\left< g^{p ^k}\mid g\in \g _j(G),\;\, jp ^k\geq i\right> .
$$
 The factors of this filtration are elementary abelian $p $-groups, so the corresponding associated Lie ring $D_p (G)$ is a Lie algebra over $\F _p $. We denote  by $L_p (G)$ the subalgebra generated by the first factor $G/G_2$. It is well known that the homogeneous components of $D_p (G)$ of degree $s$ coincide with the homogeneous components of  $ L_p (G)$ for all $s$ that are not divisible by $p $. In particular, $L_p (G)$ is nilpotent if and only if $D_p (G)$ is nilpotent. 

A group $G$ is said to satisfy a \textit{coset identity} if there is a group word $w(x_1,\dots ,x_m)$ and cosets $a_1H,\dots ,a_mH$ of a subgroup $H\leq G$ of finite index such that $w(a_1h_1,\dots ,a_mh_m)=1$ for any $h_1,\dots,h_m\in H$. Wilson and Zelmanov \cite{wize} proved that if a group $G$ satisfies a coset identity, then the Lie algebra $L_p (G)$ constructed with respect to the Zassenhaus $p $-filtration satisfies a polynomial identity. In fact, the proof of Theorem~1 in \cite{wize} can be slightly modified to become  valid for any filtration $\eqref{e-ser}$ with abelian factors of prime exponent $p $ and the corresponding associated Lie algebra.

Nilpotency of $L_p(G)$ in general does not imply nilpotency of $G$ even when $G$ is a pro-$p$ group. Still, the impact of nilpotency of $L_p(G)$ on the structure of $G$ is usually quite strong. Recall that a profinite group is said to have finite rank $r$ if every subgroup of $G$ can be generated by at most $r$ elements. We will use the following characterization of $p$-adic analytic pro-$p$ groups. 

\begin{theorem}\label{d}  Let $G$ be finitely generated pro-$p$. The following conditions are equivalent. \begin{enumerate}
\item $G$ has finite rank;
\item $G$ has an open powerful subgroup;
\item $G$ is $p$-adic analytic;
\item $L_p(G)$ is nilpotent. 
\end{enumerate}
\end{theorem}

This result goes back to Lazard~\cite{laz} and the Lubotzky-Mann theory of powerful pro-$p$ groups \cite{lubotzky-mann} (see also \cite[Proposition 1]{khushu99}).

We will also require the following result that is essentially a lemma from \cite{wize}.

\begin{lemma}\label{ad}  Let $G$ be a pro-$p$ group and $L(G)$ a Lie ring associated with some filtration of $G$. Assume that $g\in G$ is a left Engel element. Then the corresponding element of $L(G)$ is ad-nilpotent. 
\end{lemma}

\section{Local Nilpotency of Sylow $p$-subgroups} 

In this section, we prove the local nilpotency of a pro-$p$ group satisfying the hypotheses of Theorem \ref{main1}. First, we establish an important particular case. 

\begin{lemma}
\label{L:trivial_centralizer}
Let $G$ be a finitely generated pro-$p$ group satisfying the hypothesis of Theorem \ref{main1}. If $C_G(\phi)=1$, then $G$ is nilpotent.
\end{lemma}

\begin{proof} Assume that $C_G(\phi)=1$. 
Let $L=L(G)$ be the Lie ring associated with the lower central series of $G$.  Observe that $C_L(\phi)=0$. In view of Lemma \ref{ad} for every nontrivial $\psi \in \left < \phi \right >$ the centralizer $C_L(\psi)$ is spanned by elements in which every commutator is ad-nilpotent. By Lemma \ref{2000}, $L$ is nilpotent. It follows from Theorem \ref{c} that $G$ is nilpotent, as well.
\end{proof}
The main result of this section is the following theorem. 
\begin{theorem}
\label{T:local_nilpotency} Let $G$ be a finitely generated pro-$p$ group satisfying the hypothesis of Theorem \ref{main1}. Then $G$ is nilpotent.
\end{theorem}

The hypotheses of Theorem \ref{T:local_nilpotency} will be assumed throughout the rest of this section. Thus,  $G$ is a finitely generated pro-$p$ admitting a coprime automorphism $\phi$ of finite order $n$ such that $C_G(\phi)$ consists of right Engel elements while $C_G(\psi)$ consists of left Engel elements for any nontrivial $\psi \in \left < \phi \right >$. 
\begin{lemma}
\label{lemma32}
    There is a finite set $S \subseteq C_G(\phi)$  such that the quotient $G/H$ by its normal closure $H = \left< S^G \right>$ is nilpotent.
\end{lemma}

\begin{proof} Let $N$ be the normal closure of $C_G(\phi)$. Then, by Lemma \ref{L:trivial_centralizer}, $G/N$ is nilpotent, say of class $c$. Observe that $G/\gamma_{c+2}(G)$ is nilpotent and finitely generated. Therefore all  subgroups of $G/\gamma_{c+2}(G)$ are finitely generated. So there exists a finite subset $S \subseteq C_G(\phi)$ such that the image of $\left< S \right >$ covers all fixed points of $\phi$ in $G/\gamma_{c+2}(G)$. Let $H = \left < S^G \right >$ be the normal closure of $S$. The quotient $G/(H\gamma_{c+2}(G))$ is nilpotent of class $c$. It follows that $\gamma_{c+1}(G) \leq H \gamma_{c+2}(G)$. So in the quotient $G/H$ we have $\gamma_{c+1}(G/H)\leq\gamma_{c+2}(G/H)$. Since $G$ is pronilpotent, we deduce that $\gamma_{c+1}(G/H)=1$ and so $G/H$ is nilpotent, as required.
\end{proof}

We fix the notation $H = \left < S^G \right >$ and the finite set $S \subseteq C_G(\phi)$ given by the previous Lemma.  
\begin{lemma}
\label{L:34}
    The subgroup $H$ is generated by finitely many right Engel elements.
\end{lemma}

\begin{proof}
We apply Lemma \ref{lemma33} to the group $G/H'$ with $M=H/H'$ and $T=S$ and deduce that $G/H'$ is nilpotent. Therefore $H/H'$ is finitely generated as a subgroup of a finitely generated nilpotent group. The Frattini quotient $H/(H'H^p)$ is a finite elementary abelian $p$-group. Since $H$ is generated by a set of right Engel elements, conjugates of elements of $C_G(\phi)$, we can choose a finite subset of these elements whose image generates $H/(H'H^p)$. By Lemma \ref{T:burnside}, this finite set also generates the pro-$p$ group $H$.
\end{proof}

Let $L_p(H)$ be the associated Lie algebra of $H$ over $\mathbb{F}_p$ constructed with respect to the Zassenhaus $p$-filtration of $H$. 

\begin{proposition}
\label{P:nilpotency_lie_algebra}
    The Lie algebra $L_p(H)$ is nilpotent.
\end{proposition} 

This will follow from the Zelmanov's Theorem \ref{t-z} if we show that $L_p(H)$ satisfies a polynomial identity and is generated by finitely many elements such that all commutators in these elements are ad-nilpotent. This will follow from the two next lemmas.

\begin{lemma}
    The Lie algebra $L_p(H)$ satisfies a polynomial identity.
\end{lemma}

\begin{proof}
    As a profinite Engel group, $C_H(\phi) = H \cap C_G(\phi)$ is locally nilpotent by the Wilson-Zelmanov theorem \cite{wize}. It follows that $C_H(\phi)$ satisfies a coset identity on cosets of an open subgroup of $C_H(\phi)$. For example, in the group $C_H(\phi) \times C_H(\phi)$ the subsets

    \begin{equation}
        E_i = \{ (x,y) \in C_H(\phi) \times C_H(\phi) | [x,_iy]=1 \}
    \end{equation}

    \noindent are closed in the product topology, and

    \begin{equation}
        C_H(\phi) \times C_H(\phi) = \bigcup_{i=1}^{\infty}E_i.
    \end{equation}

    Hence, by the Baire category theorem (\cite[Theorem 34]{kelley}), one of these subsets $E_n$ contains an open subset of $C_H(\phi) \times C_H(\phi)$, which means that there are cosets $x_0K_1$, $y_0K_2$ of open subgroups $K_1,K_2 \leq C_H(\phi)$ such that $[x,_ny]=1$ for all $x \in x_0K_1$ and $y \in y_0K_2$, and therefore for all $x \in x_0(K_1 \cap K_2)$ and $y \in y_0(K_1 \cap K_2)$. Thus $C_H(\phi)$ satisfies a coset identity.

Let $H_i$ be the terms of the Zassenhaus $p$-filtration for $H$. The intersections $C_i = C_H(\phi) \cap H_i$ form a filtration of $C_H(\phi)$, since obviously, $[C_i,C_j] \leq C_{i+j}$. Let $\hat{L}_p(C_H(\phi))$ be the Lie algebra constructed for $C_H(\phi)$ with respect to the filtration $\{C_i\}$ and $\hat L$ the Lie algebra constructed for $H$ with respect to the filtration $\{H_i\}$. Since $\phi$ is a coprime automorphism, the fixed-point subalgebra $C_{\hat{L}}(\phi)$ is isomorphic to $\hat{L}_p(C_H(\phi))$. We apply Wilson-Zelmanov's result \cite[Theorem 1]{wize}, by which a coset identity on $C_H(\phi)$ implies that $\hat{L}_p(C_H(\phi))$ satisfies some polynomial identity.

Thus, the fixed-point subalgebra $C_{\hat{L}}(\phi)$ satisfies a polynomial identity. Hence the Lie algebra $L_p(H)$ also satisfies a polynomial identity by the Bahturin-Zaicev Theorem \ref{t-bz}.
\end{proof} 

\begin{lemma}
    The Lie algebra $L_p(H)$ is generated by finitely many elements such that all commutators in these elements are ad-nilpotent.
\end{lemma}

\begin{proof}
    By Lemma \ref{L:34} the group $H$ is generated by finitely many right Engel elements, say, $h_1, \ldots,h_m$. Their images $\bar{h}_1,\ldots, \bar{h}_m$ in the first factor $H/H_2$ of the Zassenhaus $p$-filtration of $H$ generate the Lie algebra $L_p(H)$. Let $\bar{c}$ be some commutator in these generators $\bar{h}_i$, and $c$ be the same group commutator in the elements $h_i$. For every $j$, since $[h_j,_{k_j}c]=1$ for some $k_j = k_j(c)$, we also have $[\bar{h}_j,_{k_j}\bar{c}]=0$ in $L_p(H)$. We choose a positive integer $s$ such that $p^s \geq \operatorname{max}\{ k_1, \ldots, k_m \}$. Then $[\bar{h}_j,_{p^s}\bar{c}]=0$ for all $j$. In characteristic $p$ this implies that

    \begin{equation}
    \label{Eq:32}
        [\varkappa,_{p^s}\bar{c}]=0
    \end{equation}

    \noindent for any commutator $\varkappa$ in the $\bar{h}_i$. This follows by induction on the weight of $\varkappa$ from the formula

    \begin{equation}
        [[u,v],_{p^s}w] = [[u,_{p_s}w],v] + [u,[v,_{p_s}w]]
    \end{equation}

    \noindent that holds in any Lie algebra of characteristic $p$. This formula follows from the Leibnitz law

    \begin{equation}
        [[u,v],_nw] = \sum_{i=0}^n \binom{n}{i} [[u,_iw],[v,_{n-i}w]],
    \end{equation}

    \noindent where $[a,_0b]=a$, because the binomial coefficient $\binom{p^s}{i}$ is divisible by $p$ unless $i=0$ or $i=p^s$.

Since any element of $L_p(H)$ is a linear combination of commutators in the $\bar{h}_i$, equation (\ref{Eq:32}) by linearity implies that $\bar{c}$ is ad-nilpotent of index at most $p^s$.
\end{proof}

We are now ready to complete the proof of Theorem \ref{T:local_nilpotency}.
\begin{proof}
By Lemma \ref{lemma32}, the quotient $G/H$ is nilpotent. Since $G$ is finitely generated, we conclude that $G/H$ has finite rank. 
    
We know from Proposition \ref{P:nilpotency_lie_algebra} that $L_p(H)$ is nilpotent. Since $H$ is finitely generated by Lemma \ref{L:34},  it follows that $H$ has finite rank. Thus, both $H$ and $G/H$ have finite rank, and therefore the whole pro-$p$ group $G$ has finite rank. By Theorem \ref{d}, $G$ is a $p$-adic analytic group and therefore a linear group. By Gruenberg's Theorem \ref{gruen}, right Engel elements of a linear group are contained in the hypercenter. Since $H$ is generated by right Engel elements, we obtain that $H$ is contained in the hypercenter of $G$. Note that pro-$p$ groups of finite rank satisfy the ascending chain condition for subgroups (see for example \cite[Chapter $1$, exercise $14$]{dixon}). Therefore there is a non-negative integer $k$ such that $H$ is contained in the $k$-th term of the upper central series of $G$. Since $G/H$ is nilpotent, the whole group $G$ is nilpotent. 
\end{proof} 

\section{Uniform Bound for the Nilpotency Class} 

Let $G$ be a finitely generated profinite group satisfying the hypotheses of Theorem \ref{main1}. We already know that $G$ is pronilpotent. Therefore the Sylow $p$-subgroups of $G$ are finitely generated and, by Theorem \ref{T:local_nilpotency}, they are nilpotent. By itself, this is not sufficient to deduce that $G$ is nilpotent as $G$ might have infinitely many Sylow subgroups. Therefore more work is needed. 

\begin{lemma}
\label{L:41} There is a positive integer $m$ such that $C_G(\phi)$ consists of right $m$-Engel elements while $C_G(\psi)$ consists of left $m$-Engel elements of $G$ for every nontrivial $\psi \in \left < \phi \right >$.
\end{lemma}

\begin{proof}
    In the group $C_G(\phi) \times G$, the subsets

    \begin{equation}
        E_i = \{ (x,y) \in C_G(\phi) \times G | [x,_iy]=1 \}
    \end{equation}

    \noindent are closed in the product topology. By hypothesis,

    \begin{equation}
        \bigcup_iE_i = C_G(\phi) \times G.
    \end{equation}

    Hence, by the Baire category theorem, at least one of these subsets $E_{m_0}$ contains an open subset of $C_G(\phi) \times G$, which means that there are cosets $x_0K$ and $y_0L$ of open subgroups $K \leq C_G(\phi)$ and $L \leq G$ such that $[x,_{m_0}y]=1$ for all $x \in x_0K$ and $y \in y_0L$. Observe that the indices $|C_G(\phi):K|$ and $|G:L|$ are finite and set $N_1=|C_G(\phi):K||G:L|$. It follows that for all primes $p > N_1$, the Sylow $p$-subgroups of $C_G(\phi)$ and $G$ are contained in the subgroups $K$ and $L$, respectively. Then for every prime $p > N_1$, in the Sylow $p$-subgroup $P$ the centralizer $C_P(\phi)$ consists of right $m_0$-Engel elements of $P$ (and therefore, since $G$ is pronilpotent, of right $m_0$-Engel elements of $G$). 

 Next, for a nontrivial $\psi \in \left < \phi \right >$ consider the subsets

    \begin{equation}
        F_i = \{ (x,y) \in G \times C_G(\psi) | [x,_iy]=1 \}
    \end{equation}
    of  $C_G(\psi) \times G$. Observe that thse subsets are closed in the product topology. By hypothesis,

    \begin{equation}
        \bigcup_iF_i = G \times C_G(\psi).
    \end{equation}

Hence, by the Baire category theorem, at least one of these subsets $F_j$ contains an open subset of $G \times C_G(\psi)$. We argue as above and deduce that there are numbers $N_\psi$ and $m_\psi$ such that for $p\geq N_\psi$ the centralizer $C_P(\psi)$ consists of left $m_\psi$-Engel elements of $G$. Let $m_1$ be the maximum of $m_0$ and $m_\psi$ over all nontrivial $\psi \in \left < \phi \right >$. Let $J$ be the product of the Sylow subgroups of $G$ corresponding to primes less than the maximum of $N_1$ and $N_\psi$ over all nontrivial $\psi$. We know that $J$ is nilpotent, say, of class $c$. It is clear that $m=m_1+c$ has the required property.
\end{proof}

Recall that a group is said to be of exponent $e$ if $x^e=1$ for every $x\in G$.
\begin{lemma}
\label{L:42} The fixed-point subgroup $C_G(\phi)$ is nilpotent. 
\end{lemma}

\begin{proof}
    By Lemma \ref{L:41} the centralizer $C_P(\phi)$ is an $m$-Engel group. By a theorem of Burns and Medvedev \cite{burns-medvedev}  $C_G(\phi)$ has a normal subgroup $N$ of exponent $e(m)$ such that the quotient $C_G(\phi)/N$ is nilpotent of class $c(m)$, for some numbers $e(m)$ and $c(m)$ depending only on $m$. 
    
Let $\pi$ be the set of prime divisors of $e(m)$ and write $G=H\times K$, where $H=O_\pi(G)$ and $K=O_{\pi'}(G)$. Since the set $\pi$ is finite and all Sylow subgroups of $G$ are nilpotent, it follows that $H$ is nilpotent. Since $K\cap N=1$, it follows that $C_K(\phi)$ is nilpotent of class at most $c(m)$. The lemma follows.
\end{proof} 

Let us write $d$ for the finite number of generators of $G$ and $n$ for the order of $\phi$. We already know that there are numbers $c$ and $m$ such that $C_G(\phi)$ is nilpotent of class $c$ and consists of right $m$-Engel elements while for every nontrivial $\psi \in \left < \phi \right >$ the centralizer $C_G(\psi)$ consists of left $m$-Engel elements of $G$.

\begin{proposition}
\label{P:43}
There are functions $M_0(d,n, m, c)$ and $f(d,n,m,c)$ of four positive integer values $d,n,m,c$ such that if $p >M_0(d,n,m,c)$ and $P$ is the Sylow $p$-subgroup of $G$, then $P$ is nilpotent of class at most $f(d,n,m,c)$.
\end{proposition}

Without loss of generality we can assume that $G$ is a pro-$p$ group for some prime $p$. Let $T$ be a finite quotient of $G$ by a $\phi$-invariant open normal subgroup. Consider the associated Lie ring $L(T)$ constructed with respect to the filtration of the terms $\gamma_i(T)$ of the lower central series of $T$:

    \begin{equation}
        L(T) = \bigoplus \gamma_i(T)/\gamma_{i+1}(T).    \notag
    \end{equation}

We know that this Lie ring is nilpotent of the same nilpotency class as $T$. Let $\tilde{L}=L \otimes_\mathbb{Z}\mathbb{Z}[\omega]$ be the Lie ring obtained by extending the ground ring by a primitive $n$-th root of unity $\omega$. We regard $L$ as $L \otimes 1$ embedded in $\tilde{L}$. The automorphisms of $L$ and $\tilde{L}$ induced by $\phi$ are denoted by the same letter. Since the order of the automorphism $\phi$ is coprime with the orders of the elements of the additive group of $\tilde{L}$, which is a $p$-group, we have the decomposition into analogs of eigenspaces

    \begin{equation}
        \tilde{L} = \bigoplus_{i=0}^{n-1} L_j, \operatorname{where} L_j=\{ x \in \tilde{L} |x^\phi = \omega^jx \}.    \notag
    \end{equation}

For clarity, we call the additive subgroups $L_j$ eigenspaces, and their elements eigenvectors. The decomposition can also be viewed as a $(\mathbb{Z}/n\mathbb{Z})$-grading of $\tilde{L}$, since $[L_i, L_j] \subseteq L_{i+j(\operatorname{mod} n)}$. Note that $L_0 = C_L(\phi) \otimes_\mathbb{Z} \mathbb{Z}[\omega]$.

Let $L_{(k)} = \gamma_k(T)/\gamma_{k+1}(T)$, $\tilde{L}_{(k)} = L_{(k)} \otimes_\mathbb{Z}\mathbb{Z[\omega]}$ and $\tilde{L}_{(v)k} = \tilde{L}_{(v)} \cap {L}_k$. 

\begin{lemma}
\label{L:44}
    The fixed-point subring $C_{\tilde{L}}(\phi)$ is nilpotent of class at most $c$.
\end{lemma}

\begin{proof}
    Since $\phi$ is a coprime automorphism of $T$, we have
    \begin{equation}
        C_L(\phi) = \bigoplus_i (C_T(\phi) \cap \gamma_i(T))/\gamma_{i+1}(T). \notag
    \end{equation}
    Since the fixed-point subgroup $C_T(\phi)$ is nilpotent of class $c$, the definition of the Lie products implies that the same is true for $C_L(\phi)$ and therefore also for $C_{\tilde{L}}(\phi) = C_L(\phi) \otimes_{\mathbb{Z}} \mathbb{Z}[\omega].$
\end{proof}

\begin{lemma}
\label{L:45}
    If $p > m$, then for any weights $u,v$, for any $x_0\in \tilde{L}_{(u)0}$ and any $l\in\tilde{L}_{(v)}$, we have $[x_0,_m l]=0$.
\end{lemma}

\begin{proof}
    Since $\phi$ is an automorphism of coprime order, for $x_0 \in \tilde{L}_{(u)0}$ there are elements $y_i \in C_T(\phi) \cap \gamma_u(T)$ such that $x_0 = \displaystyle \sum_{i=0}^{q-1} \omega^i\bar{y}_i$, where $\bar{y}_i$ is the image of $y_i$ in $\gamma_u(T)/\gamma_{u+1}(T)$ (here, the indices of $y_i$ are used for numbering). For any $\bar{h} \in L_{(v)}$, there is an element $h \in \gamma_v(T)$ such that $\bar{h}$ is the image of $h$ in $L_{(v)} = \gamma_v(T)/\gamma_{v+1}(T)$. Since $[y_i ,_m h]=1$ in the group $T$ by the hypothesis of Proposition \ref{P:43}, we have $[\bar{y}_i,_m \bar{h}]=0$ in $L$ for every $i$. Hence, by linearity,

    \begin{equation}
    \label{Eq:41}
        [x_0,_m\bar{h}]=0
    \end{equation} 
    in $\tilde{L}$. 
    
    Using the linearization process as in \cite[Lemma 4.5]{shumy2018} we deduce that the linearized identity
    \begin{equation}
    \label{Eq:43}
        0 = \sum_{\pi \in S_m} [x_0, a_{\pi(1)}, \ldots, a_{\pi(m)}],
    \end{equation}
    holds for any $a_1,\dots,a_m\in {L}_{(v)}$.
    
   Every element $l \in \tilde{L}_{(v)}$ can be written as a linear combination $l = l_0+\omega l_1 + \ldots + \omega^{n-1}l_{n-1}$, where $l_i \in L_{(v)}$. Then

    \begin{align}
        [x_0,_ml] = [x_0,_m (l_0+\omega l_1 + \ldots + \omega^{n-1}l_{n-1})] \notag \\
        = \sum_{i=0}^{m(n-1)}\omega^i \sum_{j_1+2j_2+\ldots+(n-1)j_{n-1}=i} \lambda_{j_0,j_1,\ldots,j_{n-1}}, \notag
    \end{align}
    where $\lambda_{j_0,j_1,\ldots,j_{n-1}}$ denotes the sum of all commutators in the expansion of the left-hand side with weight $j_s$ in $l_s$. But each of these sums is symmetric and therefore equal to $0$ as a consequence of (\ref{Eq:43}), where, if an element $a_i$ is required to be repeated $n_i$ times, the coefficient $n_i!$ appears, which is invertible in the ground ring, since $n_i < p$ and the additive group is a $p$-group.
\end{proof}

\begin{lemma}\label{46}
 Assume that $p>m$ and $1\neq\psi\in\left<\phi\right>$. Then for any weights $u,v$ and any $x\in \tilde{L}_{(u)}$ and $l \in C_{ \tilde{L}_{(v)}}(\psi)$, we have $[x,_m l]=0$.
\end{lemma}
\begin{proof}  The proof is very similar to that of Lemma \ref{L:45} taking into account that every element of $C_G(\psi)$ is left $m$-Engel in $G$ and $C_{ \tilde{L}_{(v)}}(\psi)=C_{{L}_{(v)}}(\psi) \otimes_{\mathbb{Z}} \mathbb{Z}[\omega]$. We therefore omit further details.
\end{proof}

\begin{lemma}\label{444}
 Assume that $p>m$. Then for any  $v$ and $k$ any homogeneous eigenvector $l_k\in \tilde{L}_{(v)k}$ is ad-nilpotent of index at most $m+n-1$.
\end{lemma}
\begin{proof} 
    First, consider the case where $k$ is not a generator of $\mathbb{Z}/n\mathbb{Z}$. Then there is a nontrivial $\psi\in\left<\phi\right>$ such that $\tilde{L}_{(v)k}\leq C_{\tilde{L}_{(v)}}(\psi)$. Thus, by Lemma \ref{46}, $l_k$ is ad-nilpotent of index at most $m$.
    
Next, suppose that $k$ is a generator of $\mathbb{Z}/n\mathbb{Z}$. For a homogeneous eigenvector $x_j \in \tilde{L}_{(u)j}$, the commutator

    \begin{equation}
    \label{Eq:commutator}
        [x_j,_{n+m-1}l_k] = [x_j, l_k, \ldots, l_k]
    \end{equation}

    \noindent has an initial segment of length $s+1 \leq n$ that is a homogeneous eigenvector $x_0 = [x_j,_sl_k] \in \tilde{L}_{(w)0}$, for some weight $w$. Indeed, the congruence $j + sk \equiv 0 (\operatorname{mod} n)$ has a solution $s \in \{0,1,\ldots,n-1\}$ since $k$ generates $\mathbb{Z}/n\mathbb{Z}$. There remain at least $m$ further entries of $l_k$ in (\ref{Eq:commutator}), so that we have a subcommutator of the form $[x_0,_ml_k]$, which is equal to $0$ by Lemma \ref{L:45}. Thus, by linearity, $l_k$ is ad-nilpotent of index at most $n+m-1$.
\end{proof}

We now finish the proof of Proposition \ref{P:43}.
\begin{proof} The Lie ring $L$ is generated by $d$ elements, and so $\tilde{L}$  can be generated by at most $nd$ eigenvectors, say $t_{ij}$.  By Lemma 4.6, for $p>m$ every commutator in the generators $t_{ij}$ of the Lie ring $\tilde{L}$ is ad-nilpotent of index at most $m+n-1$. The same is true for the generators in the $\phi$-invariant set
\begin{equation}
    \{\omega^kt_{ij} \ |\ i=1,\ldots,d; j=0,\ldots,n-1,k=0,\ldots,n-1 \}, \notag
\end{equation}

\noindent which consists of $n^2d$ elements. The fixed-point subring $C_{\tilde{L}}(\phi)$ is nilpotent of class at most $c$ by Lemma \ref{L:44}. Thus, for $p>m$ the Lie ring $\tilde{L}$ and its group of automorphisms $\left < \phi \right >$ satisfy the hypotheses of Proposition \ref{p-danilo}.  By this proposition, there exist positive integers $e$ and $r$ depending only on $d,n,m,c$ such that $e\gamma_r(\tilde{L})=0$. The additive group of $\tilde{L}$ is a $p$-group. Therefore, if $p>e$, then $e$ is invertible in the ground ring, so that we obtain $\gamma_r(\tilde{L})=0$. It remains to put $M_0(d,n,m,c)=\operatorname{max}\{m,e\}$ and $f(d,n,m,c)=r-1$.

We thus proved that for $p>M_0(d,n,m,c)$ every finite quotient of $P$ by a $\phi$-invariant normal open subgroup is nilpotent of class at most $f(d,n,m,c)$. Therefore $P$ is nilpotent of class at most $f(d,n,m,c)$ if $p>M_0(d,n,m,c)$.
\end{proof}

We finally combine all the results in the proof of Theorem \ref{main1}. 

\begin{proof}  Recall that $G$ is a pronilpotent group admitting a coprime automorphism $\phi$ of order $n$ such that $C_G(\phi)$ consists of right Engel elements while for any nontrivial $\psi \in \left < \phi \right >$ the centralizer $C_G(\psi)$ consists of left Engel elements. Any finite set $S \subseteq G$ is contained in the $\phi$-invariant finite set $S^{\left <  \phi \right >} = \{ s^{\phi^k} | s \in S,k=0, 1, \ldots, n-1 \}$. Therefore we can assume that the group $G$ is finitely generated, say, by $d$ elements, and then need to prove that $G$ is nilpotent. 

By Lemma \ref{L:41} there is a positive integer $m$ such that $C_G(\phi)$ consists of right $m$-Engel elements while $C_G(\psi)$ consists of left $m$-Engel elements of $G$ for every nontrivial $\psi \in \left < \phi \right >$. Moreover, by Lemma \ref{L:42}, $C_G(\phi)$ is nilpotent, say, of class $c$.

Further, let $M_0=M_0(d,n,m,c)$ be the number given by Proposition \ref{P:43}. Then for every prime $p > M_0$ the Sylow $p$-subgroup of $G$ is nilpotent of class at most $f(d,n,m,c)$ for the function given by Proposition \ref{P:43}. Since every Sylow $p$-subgroup is nilpotent by Theorem \ref{T:local_nilpotency}, we conclude that $G$ is nilpotent. The proof is complete.
 \end{proof}

{\bf Declaration.} The authors declare no competing or financial interests that could have influenced the work reported in this paper.\bigskip

{\bf Acknowledgment.} {The work of the second author was supported by FAPDF and CNPq.}

\end{document}